\documentclass[12pt]{article}
\usepackage[utf8]{inputenc}
\usepackage{amsmath}
\usepackage{amsthm}
\usepackage{amsfonts}
\usepackage{amssymb}
\usepackage{enumerate}
\usepackage[autostyle, english = american]{csquotes}
\usepackage[shortlabels]{enumitem}
\usepackage[left=1.5in, right=1.5in, top= 1.25in, bottom=1.25in]{geometry}
\usepackage{mathtools}
\usepackage{gensymb}
\usepackage{tikz}
\usepackage{circuitikz}
\usepackage{url}
\usepackage{ifthen}
\usepackage[hidelinks]{hyperref}
\usepackage{parskip}
\usepackage{longtable}
\usepackage[dvipsnames]{xcolor}
\usepackage{bbm}
\usepackage[letterspace=25]{microtype}

\newcommand{\titlefont}{\fontfamily{lms}\selectfont\bfseries\LARGE} 

\makeatletter
\renewcommand{\@maketitle}{
	\newpage\null\vskip 2em
	\begin{center}
		\let\footnote\thanks
		{\titlefont \@title \par}
		\vskip 1.5em
		{\large\lineskip .5em
			\begin{tabular}[t]{c}\@author\end{tabular}\par}
		\vskip 1em
		{\large \@date}
	\end{center}
	\par\vskip 1.5em}
\makeatother

\MakeOuterQuote{"}

\def\contra{\tikz[baseline, x=0.22em, y=0.22em, line width=0.032em]\draw (0,2.83)--(2.83,0) (0.71,3.54)--(3.54,0.71) (0,0.71)--(2.83,3.54) (0.71,0)--(3.54,2.83);}

\makeatletter
\newcommand{\sqcdot}{\mathbin{\mathpalette\sq@cdot\relax}}
\newcommand{\sq@cdot}[2]{
	\vcenter{\hbox{$\m@th#1\text{\rule{0.55ex}{0.55ex}}$}}}
\makeatother

\newcommand{\resultfont}{\fontfamily{put}\selectfont} 

\newtheoremstyle{spaced}
{1em}
{0pt}
{\linespread{1.1}\resultfont\small\lsstyle}
{}        
{\bfseries}
{.}       
{.5em}   
{}       

\newtheoremstyle{spacedremark}
  {1em}                    
  {0.5\topsep}              
  {\normalfont}         
  {}                         
  {\itshape}
  {.}
  {5pt plus 1pt minus 1pt}
  {}

\newcommand{\claimlistsetup}{
	\leftmargin=2em \rightmargin=2em    
	\topsep=\smallskipamount            
	\partopsep=0pt \itemsep=0pt
	\parsep=\parskip                    
	\listparindent=\parindent}          

\newenvironment{claim}
{\list{}{\claimlistsetup}\item\relax\textbf{Claim.}\ \ignorespaces}
{\endlist}

\newenvironment{claim_proof}
{\list{}{\claimlistsetup}\item\relax
	\pushQED{\qed}
	\textit{Proof of Claim.}\ \ignorespaces}
{\popQED\endlist}

\theoremstyle{spaced}
\newtheorem{theorem}{Theorem}[section]
\newtheorem{lemma}[theorem]{Lemma}
\newtheorem{proposition}[theorem]{Proposition}
\newtheorem{defi}[theorem]{Definition}
\newtheorem{corollary}[theorem]{Corollary}
\newtheorem{question}[theorem]{Question}

\newtheorem{observation}[theorem]{Observation}
\newtheorem*{observation*}{Observation}

\theoremstyle{spacedremark}
\newtheorem{remark}[theorem]{Remark}
\newtheorem*{remark*}{Remark}

\theoremstyle{spaced}
\newtheorem{lettered}{Theorem}
\newenvironment{letteredthm}[1]
  {\renewcommand\thelettered{#1}\begin{lettered}}
  {\end{lettered}}

\title{All Finite Groups Admit Palindromic Hamiltonian Walks}
\author{Joshua Birns}
\date{December 13, 2026}

\begin{document}
	\maketitle
	
	\begin{abstract}
		We introduce to the literature the notion of a palindromic Hamiltonian walk from an open problem of Peter Kagey. We find the uncommon occurrence of a non-trivial positive result for all finite groups: that all finite groups admit a palindromic Hamiltonian walk.
	\end{abstract}
	
	\section{Introduction}
	We consider a problem from Peter Kagey's open problem collection \cite{Kagey_2020}.
	\begin{defi}\label{d. palindromic Hamiltonian walk}
		Let $G$ be a finite group of order $n$ and we call a sequence $(g_i)_{i=1}^{n-1}$ \emph{Hamiltonian} if the set of partial products $\{(p_i)_{i=1}^{n}\}$ equals $G$ as sets where $p_1=e$ and $p_i=g_1g_2\dots g_{i-1}$. A sequence is a \emph{palindromic Hamiltonian walk} if $(g_i)_{i=1}^{n-1}$ is Hamiltonian and $g_i=g_{n-i}$ for all $1\leq i\leq n-1$.
	\end{defi}
	
	The problem posed is
	\begin{question}
		Does every finite group have a palindromic Hamiltonian walk?
	\end{question}
	We provide the affirmative answer

	\begin{letteredthm}{A}\label{t. main theorem}
		All finite groups admit a palindromic Hamiltonian walk.
	\end{letteredthm}

    In fact, we will prove a slightly stronger and more technical theorem (see \S\ref{sec: eliminations}) which contains the above result.
        
	The naming of the sequence "palindromic Hamiltonian walk" seemingly comes from the fact that the sequence describes an ordered list of edges on the complete Cayley digraph which both forms a Hamilton path and is a palindrome. Amusingly, it turns out that Hamiltonicity will be central to the proof of Theorem \ref{t. main theorem}, but it will be the Hamiltonicity of a completely different graph.
	
	This problem does not appear to be approached anywhere in the literature, however does bear some resemblance to existing theory, with some notable differences. In 1961, Gordon \cite{gordon1961sequences} introduced the notion of a sequenceable group: a group whose elements can be ordered $(g_1,\dots,g_n)$ such that the partial products $(g_1,g_1g_2,\dots,g_1\dots g_n)$ are the $n$ distinct elements of the group. This shares the notion of "Hamiltonicity" with our stated problem, however we drop the distinctness requirement of the list from which the partial products are built, and instead replace it with the palindromic requirement. A good survey of results in this area can be found in Ollis \cite{Ollis_2002}. Notably the property of being sequenceable is not universal.
	
	It is worth specialising further in this area to the notion of a symmetric sequencing of a group, which is a sequencing of the form \[(e,b_2,b_3,\dots,b_n,z,b_n^{-1},\dots,b_3^{-1},b_2^{-1})\] First introduced in \cite{anderson1976sequencings}, symmetrically sequenceable groups are obviously a more restrictive set than sequenceable groups but nonetheless share aesthetic similarities to our problem. The rest of the problems that have strong connections to this field, such as complete mappings and latin squares, share other similarities. We will see later that the notion of double cosets as used in the proof of the Hall-Paige Theorem also have application in our solution albeit in a different guise.
	
	Generally, non-trivial statements about groups have some restriction condition; much of the work on sequenceable groups is on classifying which groups are sequenceable -- similarly for the related problems in the area. Thus it is somewhat surprising that Theorem \ref{t. main theorem} is a universal statement for finite groups.
	
	The proof of Theorem \ref{t. main theorem} uses the \emph{classification of finite simple groups }(CFSG), which was recently verified in Lean \cite{axiom-cfsg}. Our approach is to show that a minimal counterexample must be simple. Then, for all simple groups, we either construct a palindromic Hamiltonian walk explicitly or show that the group cannot be a minimal counterexample. The main result then follows.

    \begin{remark*}
	    For the rest of this paper, it is assumed that all groups are finite. Moreover, unless otherwise specified, actions are left actions and permutations are composed such that the rightmost factor acts first.
    \end{remark*}
	
	\section*{Acknowledgements}
	The author would like to thank his Ph.D. advisor, Dr. Eric Ramos, for his guidance throughout the course of this work. The author also thanks Isaac Kaufmann for his collaboration on Lemma \ref{l. reduction Lemma} and Proposition \ref{p. S_n has palindromic Hamiltonian walk}.
	
	\section*{AI Disclosure}
	OpenAI's model ChatGPT Sol 5.6 was used in this work in the following specific ways:
	\begin{itemize}
		\item To discuss the "start in the centre of the path and work outwards" idea discussed in the opening of section \S\ref{sec. preliminaries to palindromic transversal criteria}, which later developed into the four criteria schematic used in the main body of the work, as well as some of the independent methods discussed in section \S\ref{sec. independent methods}.
		\item To perform an initial literature search for actions to be used in the appendices \S\ref{sec: lie} and \S\ref{sec: sporadic}, however this was full of errors and hallucinations. Consequently, most of the sourcing and referencing was redone manually.
		\item To draft the GAP code to construct the desired orbit graph of the primitive action of $J_3/L_2(16).2$ and to find a Hamilton path on it in section \S\ref{group: J3}. 
	\end{itemize}

    Anthropic's model Claude Opus 5.5 was used to check for errors and typos. This included finding literature for group actions in \S\ref{group: classical} and \S\ref{group: Tits}.
	
	None of the writing of this paper was done by AI.
    
	\section{Reduction of the Problem}
	
	We provide a complementary definition to definition \ref{d. palindromic Hamiltonian walk},
	\begin{defi}
		Let $H\le G$ and $r=[G:H]$. Let $(a_i)_{i=1}^{r-1}$ be a sequence of elements of $G$ such that the partial products ${(k_i)_{i=1}^{r}}$ lie in distinct left cosets of $H$, where $k_1=e, k_i=a_1a_2\dots a_{i-1}$. Furthermore, let $a_i=a_{r-i}$ for all $1\le i\le r-1$. Then the sequence $(a_i)_{i=1}^{r-1}$ is said to be a \emph{palindromic transversal for $G/H$}, or a \emph{palindromic transversal for $H$} with the ambient group implicit.
	\end{defi}
	
	We now provide the lemma which functions as our main approach to reduce this problem, and is a key tool in the solution method.
	
	\begin{lemma}[Reduction Lemma]\label{l. reduction Lemma}
		Let $G$ be a group and $H\leq G$ a subgroup, writing $G/H$ for the left cosets of $H$. If $H$ has a palindromic Hamiltonian walk and $G/H$ has a palindromic transversal, then $G$ has a palindromic Hamiltonian walk.
	\end{lemma}
	\begin{proof}
		Let $(h_i)_{i=1}^{|H|-1}$ be a palindromic Hamiltonian walk on $H$, and write $W = h_1h_2h_3\dots h_{|H|-2}h_{|H|-1} =  h_1h_2h_3\dots h_2h_1$. Let $(a_i)_{i=1}^{[G:H]-1}$ be the palindromic transversal on $G/H$.
		
		Write $(\gamma_i)_{i=1}^{[G:H]-1}$ for the sequence where $\gamma_i = W^{-1}a_i$ and note that the sequence $(\gamma_i)$ is palindromic because $(a_i)$ is palindromic.
		
		Given sequences, $S,T$, write $S\sqcdot T$ to represent their concatenation. We claim that $$(h_i)_{i=1}^{|H|-1}\sqcdot(\gamma_1)\sqcdot(h_i)_{i=1}^{|H|-1}\sqcdot(\gamma_2)\sqcdot\dots \sqcdot(h_i)_{i=1}^{|H|-1}\sqcdot(\gamma_{[G:H]-1})\sqcdot(h_i)_{i=1}^{|H|-1}$$ is a palindromic Hamiltonian walk for $G$.
		
		This sequence is obviously palindromic, now we just need to show that it is Hamiltonian. Indeed, observe that
		\begin{align*}
			\bigg(\prod_{i=1}^{|H|-1}h_i&\bigg) \gamma_1 \bigg(\prod_{i=1}^{|H|-1}h_i\bigg) \dots \bigg(\prod_{i=1}^{|H|-1}h_i\bigg) \gamma_{t} h_1h_2\dots h_s \\
			&= W(W^{-1}a_1)W\dots W(W^{-1}a_t) h_1h_2\dots h_s\\
			&=a_1\dots a_t h_1\dots h_s\\
			&\in a_1\dots a_tH\hspace{3pt}\forall t,s
		\end{align*}
		and so the walk transverses the cosets, never revisiting a coset it has left. Also notice that since the $(h_i)$ form a Hamiltonian walk on $H$, they hit every member of each coset in their respective walks there (as basepoint for a walk has no effect on Hamiltonicity by the bijections formed via the regular action on $G$). Therefore the walk in the claim is a palindromic Hamiltonian walk on $G$.
	\end{proof}
	
	\begin{corollary}\label{c. normal reduction}
		Let $G$ be a group and $N\triangleleft G$ a non-trivial normal subgroup. If $N$ and $G/N$ have a palindromic Hamiltonian walk then so does $G$.
	\end{corollary}
	\begin{proof}
		Observe that a palindromic Hamiltonian walk on $G/N$ as a group is a palindromic transversal on $G/N$ as the set of cosets. Then apply Lemma \ref{l. reduction Lemma}.
	\end{proof}
	
	\begin{corollary}\label{c. min c/e is simple}
		A minimal counterexample to Theorem \ref{t. main theorem} must be simple.
	\end{corollary}
	\begin{proof}
		Suppose a minimal counterexample $G$ is nonsimple. Then it has a non-trivial normal subgroup $N\triangleleft G$. Consequently $N,G/N$ both have palindromic Hamiltonian walks by minimality of $G$. Therefore $G$ has a palindromic Hamiltonian walk by Corollary \ref{c. normal reduction} \contra
	\end{proof}
	
	This motivates us to study the CFSG and eliminate the groups therein. We could of course find palindromic Hamiltonian walks explicitly when readily available, but it is easy to see the following:
	
	\begin{corollary}\label{c. min c/e has no palindromic transversal}
		A minimal counterexample to Theorem \ref{t. main theorem} has no proper subgroup $H$ admitting a palindromic transversal.
	\end{corollary}
	\begin{proof}
		Suppose a minimal counterexample $G$ admits a palindromic transversal on $G/H$ for a proper subgroup $H$. But by minimality of $G$, we have that $H$ also admits a palindromic Hamiltonian walk and thus so does $G$ by Lemma \ref{l. reduction Lemma} \contra
	\end{proof}
	
	Hence we now construct tools to attack the CFSG and show that every finite simple group within either admits a palindromic Hamiltonian walk explicitly or admits a palindromic transversal for some proper subgroup $H$. We begin with the two families for which we construct explicit palindromic Hamiltonian walks.

	\section{Cyclic and Alternating Groups}
	The first case is elementary:
	\begin{proposition}\label{p. C_n have palindromic Hamiltonian walk}
		All cyclic groups admit a palindromic Hamiltonian walk.
	\end{proposition}
	\begin{proof}
		Let $G=C_n$ with generator $g$. Then $(g)_{i=1}^{n-1}$ is a palindromic Hamiltonian walk.
	\end{proof}
	
	Following this we can quickly derive the result for soluble groups, which (barring prime cycles) are not simple. However, they will provide base cases for induction arguments to follow shortly, as well as leading to a more general result that can be used to find palindromic transversals in simple groups admitting soluble factorisations, for example the Mathieu groups $M_{11},M_{12},M_{23}$. This however, is not our main approach, so the soluble factorisation result (Theorem \ref{t. soluble factorisation}) and its consequences will be discussed in our independent methods section \S\ref{sec. independent methods}.
	
	\begin{corollary}\label{c. soluble}
		All soluble groups admit a palindromic Hamiltonian walk.
	\end{corollary}
	\begin{proof}
		Recall that a group $G$ is soluble if and only if all of its composition factors are cyclic (equivalently abelian). Now we induct on $|G|$.
		
		If $|G| = 1$ then $G$ has the trivial palindromic Hamiltonian walk.\\
		If $G$ is simple then we are done by Proposition \ref{p. C_n have palindromic Hamiltonian walk}.\\
		Now $G$ is not simple. Let $\{e\}=G_0\triangleleft G_1\triangleleft\dots\triangleleft G_k = G$, $k>1$ be a composition series of $G$. By Lagrange's Theorem, $|G_{k-1}|,|G/G_{k-1}|<|G|$ and so by the induction hypothesis both $G_{k-1}$ and $G/G_{k-1}$ have palindromic Hamiltonian walks, since subgroups and quotients of soluble groups are also soluble. Thus $G$ has a palindromic Hamiltonian walk by Corollary \ref{c. normal reduction}.
	\end{proof}
	
	We now motivate the construction of a palindromic Hamiltonian walk on the alternating group $\mathfrak{A}_n$ by a construction on the symmetric group $\mathfrak{S}_n$.
	
	\begin{proposition}\label{p. S_n has palindromic Hamiltonian walk}
		$\mathfrak{S}_n$ admits a palindromic Hamiltonian walk for all $n$.
	\end{proposition}
	
	\begin{proof}
		We prove by induction on $n$. We have that for $n\leq 4, \mathfrak{S}_n$ is soluble and so by Corollary \ref{c. soluble} has a palindromic Hamiltonian walk.\\
		Consider the inclusion $\mathfrak{S}_{n-1}\xhookrightarrow{}\mathfrak{S}_n$, as the elements fixing $n$ in the canonical action on $[n]$. Define $F(i) := \{g\in\mathfrak{S}_n: g(n) = i\}$, again understanding $\mathfrak{S}_n$ as acting on $[n]$. Then we observe that $F(n)\cong \mathfrak{S}_{n-1}$ and that $\mathfrak{S}_n/F(n)=\{F(1),\dots,F(n)\}$.
		
		By the induction hypothesis, $\mathfrak{S}_{n-1}$ has a palindromic Hamiltonian walk. Also $\mathfrak{S}_{n}/F(n)$ admits a palindromic transversal, namely by repeating an $n$-cycle, e.g. $((1\hspace{3pt}n\hspace{3pt}(n-1)\dots 3\hspace{3pt}2))_{i=1}^{n-1}$, observing in this example that 
		$$(1\hspace{3pt}n\hspace{3pt}(n-1)\dots 3\hspace{3pt}2)^k\in F(n-k)\hspace{2pt}\forall \,0\leq k\leq n-1$$
		Therefore, by Lemma \ref{l. reduction Lemma}, $\mathfrak{S}_n$ has a palindromic Hamiltonian walk.    
	\end{proof}
	
	We now extend this construction to find palindromic Hamiltonian walks for the alternating groups. However integer parity will come into play due to cycle parity being an inherent feature of the alternating groups.
	
	\begin{proposition}\label{p. A_n has palindromic Hamiltonian walk}
		Any alternating group $\mathfrak{A}_n$ admits a palindromic Hamiltonian walk.
	\end{proposition}
	\begin{proof}
		We proceed similarly to Proposition \ref{p. S_n has palindromic Hamiltonian walk}, by induction on $n$. We have that for $n\leq 4, \mathfrak{A}_n$ is soluble and so by Corollary \ref{c. soluble} has a palindromic Hamiltonian walk.\\
		Consider the inclusion $\mathfrak{A}_{n-1}\xhookrightarrow{}\mathfrak{A}_n$ as in the case of $\mathfrak{S}_n$, defining $F(n)$ similarly.
		
		Suppose $n$ is odd. Since $n$-cycles are in $\mathfrak{A}_n$, we may use an identical argument to Proposition \ref{p. S_n has palindromic Hamiltonian walk} to deduce that $\mathfrak{A}_n$ has a palindromic Hamiltonian walk.
		
		Now $n$ is even. We construct a palindromic transversal on $\mathfrak{A}_n/F(n)$. Let
		$$a_i=\begin{cases}
			(n \hspace{3pt}(n-i) \hspace{3pt} i) & i<\frac{n}{2}\\
			(n \hspace{3pt}\frac{n}{2} \hspace{3pt} 1) & i=\frac{n}{2}\\
			(n \hspace{3pt}i \hspace{3pt} (n-i)) & i>\frac{n}{2}\\
		\end{cases}$$
		It is easy to check that $a_1a_2\dots a_t\in F(n-t)\hspace{3pt}\forall t$ and that the sequence is palindromic. Thus by the induction hypothesis and Lemma \ref{l. reduction Lemma}, we have a palindromic Hamiltonian walk on $\mathfrak{A}_n$.
	\end{proof}

	\section{Main Tools}
	
	There are many possible methods for finding palindromic Hamiltonian walks (or necessitating their existence), and the ones we document in this paper are by no means exhaustive. We have already mentioned above (when discussing soluble factorisation) that we will not show all of these in our main proof of Theorem \ref{t. main theorem}, and indeed we document some independent methods in section \S\ref{sec. independent methods}. In the main body of this work, we choose an approach to attack the finite simple groups of Lie type and the sporadic groups under a single unifying framework and eliminate them as minimal counterexamples by applying Corollary \ref{c. min c/e has no palindromic transversal}.
	
	To do this we create four criteria and use one computer-assisted proof. The four criteria deal with all but one group. The single remaining group --- the Janko group $J_3$ --- we eliminate with a computer search having identical motivation to the criteria we will use.
	
	\subsection{Method Motivation}\label{sec: method motivation}
	Let us begin our discussion on motivation by defining our terms and conventions for some standard algebra. We follow the conventions of Godsil and Royle \cite{godsil2001algebraic}.
	
	\begin{defi} Let $G$ act on a set $\Omega$ and $x$ be a point of $\Omega$.
		\begin{enumerate}[(i)]
			\item The \emph{point stabiliser} is the group $G_x\coloneq \{y\in G\mid y(x)=x\}$.
			\item The orbits of $G$ on $\Omega\times\Omega$ are called \emph{orbitals}.
			\item The \emph{transpose} of an orbital $\omega$, written $\omega^T\coloneq \{(y,x):(x,y)\in \omega\}$
			\item If an orbital $\omega$ satisfies $\omega=\omega^T$ we say that it is \emph{symmetric}.
		\end{enumerate}
		
	\end{defi}
	
	Recall the classical result \cite[Lemma 2.4.1]{godsil2001algebraic}:
	\begin{lemma}\label{l. orbit-orbital bijection}
		Let $G$ be a group acting transitively on the set $\Omega$ and let $x$ be a point of $\Omega$. Then there is a bijection between the orbitals of $G$ and the orbits of $G_x$ on $\Omega$.
	\end{lemma}
	
	\begin{defi}
		Let $G$ act on $\Omega$, let $x\in \Omega$, and $O$ be a $G_x$-orbit. Then the \emph{associated orbit graph} of $O$ is the digraph with vertices $\Omega$ and edges $\omega$ where $\omega$ is the orbital associated with the orbit $O$. If the orbital is symmetric then we say the orbit is \emph{self-paired} and the digraph is a graph.
	\end{defi}
	
	In his reduction of the Hall-Paige Theorem (the then Hall-Paige Conjecture), Wilcox \cite{wilcox2009reduction} turned to working with a very coarse structure: the double coset, $H\backslash G/H$. It turns out that this structure is also useful to us in finding palindromic transversals due to the following:
	
	\begin{observation}
		A double coset $HgH$ is the union of an $H$-orbit on $G/H$ --- the orbit containing $gH$ consists of the left cosets contained in $HgH$. This gives a bijection between the double cosets and the $H$-orbits (and consequently the orbitals of $G$).
	\end{observation}
	
	The framework we design focuses on choosing graphs associated with a given group which imply the existence of a palindromic transversal when a Hamilton path is present. To that end, we will employ classical results from graph theory to give sufficient conditions for Hamiltonicity of a graph.
	
	Using criteria centred on Dirac's Theorem \cite{dirac1952some}, this approach eliminates all but 7 groups in the set of Lie type groups and sporadic groups. 6 of the 7 remaining groups are eliminated via a criterion using Jackson's Theorem \cite{jackson1980hamilton}. The last group is eliminated by finding such a Hamilton path computationally.
	
	\subsection{Preliminaries to the palindromic transversal Criteria}\label{sec. preliminaries to palindromic transversal criteria}
	Hamiltonian cycles on Cayley graphs were first studied by Rapaport-Strasser \cite{rapaport1959cayley} and a modern survey (in which a novel universal result for groups is also found) was completed by Pak and Radoi{\v{c}}i{\'c} \cite{pak2009hamiltonian}. The methods used there initially seem promising for this problem, but have no obvious way to guarantee palindromicity, since they start at one end and find the rest of the cycle in an exploratory fashion without the capacity for any "foresight", so to speak. However, an idea to overcome this barrier would be to start in what would become the centre of the walk/cycle and work outwards in both directions simultaneously. This idea as a direct adaptation does not work immediately but, when intertwined with the notion of double cosets, inspires the following approach.
	
	\begin{defi}[Coset-pair colour]
		For left cosets $xH, yH\in G/H$ define
		$$\kappa(xH,yH)\coloneq Hx^{-1}yH$$
		This forms a double coset, which we use as a colour for an ordered pair of cosets. The choice of representatives have no effect on the colouring.\\ Note that $\kappa(yH,xH)=\kappa(xH,yH)^{-1}$.
	\end{defi}
	
	The following lemma shows where the connection between coset-pair colour and palindromic transversals begins to form:
	
	\begin{lemma}[Paired extension]\label{l. paired extension}
		Let $xH,uH,vH,yH\in G/H$. Suppose that $\kappa(xH,uH)=\kappa(vH,yH)$, then there exists some $a\in G$ such that 
		$$ua^{-1}H=xH,\hspace{1cm} vaH=yH$$
		That is, colour preservation means we can move outwards from the centre with a symmetric choice of representatives in a palindromic transversal.
	\end{lemma}
	\begin{proof}
		Let $\kappa(xH,uH)=\kappa(vH,yH)=HjH$. Since $\kappa(xH,uH)=Hx^{-1}uH=HjH$ we have 
		\begin{align*}
			x^{-1}u&=h_1jh_2\text{ for some $h_1,h_2\in H$}\\
			x&=uh_2^{-1}j^{-1}h_1^{-1}\\
			\implies xH&=uh_2^{-1}j^{-1}H
		\end{align*}
		Similarly, there is some $h_3,h_4\in H$ such that 
		\begin{align*}
			v^{-1}y&=h_3jh_4\\
			\implies yH&=vh_3jH
		\end{align*}
		
		Thus, choosing $a=h_3jh_2$ we have that
		$$ua^{-1}H=uh_2^{-1}j^{-1}h_3^{-1}H=uh_2^{-1}j^{-1}H=xH$$
		and
		$$vaH=vh_3jh_2H=vh_3jH=yH$$
		as required.
	\end{proof}
	
	With this in hand, we can now show an equivalence of palindromic colour sequence and the existence of a palindromic transversal. The criteria that we shall describe in the next subsection are designed to make the existence of palindromic colour sequences immediate and thus our desired palindromic transversals exist.
	
	\begin{proposition}\label{p. coset pair colour iff palindromic transversal}
		Let $H\le G$. Then $G/H$ admits a palindromic transversal $\iff$ the cosets can be ordered as $(C_1,\dots,C_{[G:H]})$ such that the consecutive coset-pair colours form a palindrome. That is,
		$$\kappa(C_i,C_{i+1})=\kappa(C_{[G:H]-i},C_{[G:H]-i+1})\hspace{1cm}\forall \hspace{3pt} 1\le i\le [G:H]-1$$ 
	\end{proposition}
	\begin{proof}
		$(\implies)$ Let $(a_i)^{[G:H]-1}_{i=1}$ be a palindromic transversal for $G/H$, and 
        $$\bigg(p_i=\prod_{j=1}^i a_j\bigg)_{i=0}^{[G:H]-1},\text{ defining $p_0=e$}$$
		be the set of coset representatives formed by partial products. Then
		$$\kappa(p_{i-1}H,p_iH)=Hp_{i-1}^{-1}p_iH=Ha_iH$$
		and so these double cosets form a palindrome since the $(a_i)$ do.
		
		$(\impliedby)$ Now suppose the cosets are ordered such that their colour sequence is a palindrome. WLOG the first coset is $H$ as otherwise we may left-multiply all cosets by some element to obtain this (the left regular action has no effect on a coset-pair colour sequence).

		We construct a palindromic transversal by working from the centre of the sequence outwards. If $[G:H]$ is odd then start with the central coset from the assumed sequence; if even start with the middle two and choose any element realising their transition to be the central element of the palindromic transversal. Now working outwards from the centre, we have that the coset-pair colours are the same by the palindromicity assumption, and so we apply Lemma \ref{l. paired extension} to choose some element $a$ which extends the transversal sequence on both sides of the central block in a colour-preserving fashion. Continuing inductively we obtain a palindromic transversal -- the transversal being automatic from the set of cosets and the palindromicity coming from the paired extension of Lemma \ref{l. paired extension}.
	\end{proof}

    \begin{remark}
        In summary, the architecture we have created above is entirely in service of being able to take a palindromic colour sequence of cosets of $H$ (whose existence we will discuss in the next subsection) and lifting it to a palindromic transversal of $G/H$.
    \end{remark}
	
	\subsection{Palindromic Transversal Criteria}
	
	We have already mentioned that we wish to find criteria that make the existence of palindromic colour sequences immediate. The idea to do this is as follows:
	
	In an associated orbit graph of an action $G/H$, the edges correspond to the elements of the corresponding orbital. A Hamilton path in this graph provides an ordered set of $[G:H]-1$ directed edges and a directed edge $(xH,yH)$ can be given a colour $\kappa(xH,yH)$. Note now that since all the edges belong to the same orbital, then the coset-pair colours must all be equal! Thus a Hamilton path in such a graph creates an ordering of the cosets of $G/H$ such that the coset-pair colour sequence is constant, and therefore (trivially) palindromic. 
	
	Given a group $G$, this motivates us to find actions that have an orbit whose associated orbit graph has a Hamilton path which can be easily deduced from sufficient conditions for Hamiltonicity.
	
	We now construct our first criterion, from which two others follow and a third is inspired. First we require a classical corollary of Dirac's Theorem in graph theory.
	
	\begin{lemma}\label{l. Dirac path}separate
		Let $\Gamma$ be a graph with $|\Gamma|\ge2$ and $\delta(\Gamma)\ge \frac{|\Gamma|-1}{2}$, then $\Gamma$ has a Hamilton path.
	\end{lemma}
	\begin{proof}
		Form the cone graph $C(\Gamma)$. Then $\delta(C(\Gamma))=\delta(\Gamma)+1\ge \frac{|\Gamma|+1}{2}=\frac{|C(\Gamma)|}{2}$ and so by Dirac's Theorem \cite{dirac1952some} the graph has a Hamilton cycle. Deleting the cone vertex gives a Hamilton path in $\Gamma$.
	\end{proof}
	
	\begin{theorem}[Dense Orbital Criterion]\label{t. dense orbital}
		Let $G$ act faithfully and transitively on $G/H$ by left multiplication and let $n=[G:H]$. Suppose a self-paired orbit has an associated (regular) graph with degree $d\ge \frac{n-1}{2}$. Then $G/H$ admits a palindromic transversal.
	\end{theorem}
	\begin{proof}
		Let the orbit graph in question be $\Gamma$. Since the orbit is self-paired, the graph is undirected. Then by the assumption on degree and Lemma \ref{l. Dirac path}, $\Gamma$ has a Hamilton path. Every vertex of the path is a distinct coset and each edge of that path corresponds to a transition with the same coset-pair colour, so Proposition \ref{p. coset pair colour iff palindromic transversal} gives a palindromic transversal.
	\end{proof}
	
	\begin{remark}
		By making the bound strict, the self-paired orbit requirement becomes automatic and so we will also refer to this version of the result, Corollary \ref{c. weak Dense Orbital Criterion}, as the Dense Orbital Criterion.
	\end{remark}
	
	\begin{corollary}[Dense Orbital Criterion]\label{c. weak Dense Orbital Criterion}
		Let $G$ act faithfully and transitively on $G/H$ by left multiplication and let $n=[G:H]$. Suppose an orbit has an associated (regular) graph with degree $d> \frac{n-1}{2}$. Then $G/H$ admits a palindromic transversal.
	\end{corollary}
	\begin{proof}
		Let $O$ be the orbital whose associated graph has degree $d> \frac{n-1}{2}$. Then $O^T$ also has degree $d> \frac{n-1}{2}$. Suppose for contradiction that $O\neq O^T$. The members of the orbital partition the edges of the graph $K_\Omega$ and so $d+d=2d\le n-1$ \contra. Hence $O=O^T$ and the orbital is symmetric. Thus we may now apply Theorem \ref{t. dense orbital}.
	\end{proof}

	\begin{defi}
		The \emph{permutation rank} of an action is the number of orbits of a point stabiliser.
	\end{defi}
	
	The permutation ranks of minimal actions of the finite simple groups are known. It turns out that for the smallest possible ranks (2 and 3) we can automatically reach the conditions required to apply Theorem \ref{t. dense orbital}. This leads us to provide two new criteria.
	
	\begin{corollary}[Rank 2 Criterion]\label{c. rank 2}
		If $G$ acts faithfully and transitively on $G/H$ and the permutation rank of the action is 2, then $G/H$ admits a palindromic transversal.
	\end{corollary}
	\begin{proof}
		If the action has rank 2, then there is only one non-trivial suborbit and consequently, one non-trivial orbital. Necessarily it is symmetric. The associated orbit graph is $K_n$ and so we are done by Theorem \ref{t. dense orbital}.
	\end{proof}
	
	\begin{proposition}[Rank 3 Criterion]\label{p. rank 3}
		Let $G$ be a nonabelian finite simple group which acts faithfully and transitively on $G/H$ for some subgroup $H$. Suppose that the permutation rank of the action is 3, then $G/H$ admits a palindromic transversal.
	\end{proposition}
	\begin{proof}
		Let $\Omega=G/H$ and $|\Omega|=n$. If the action has rank 3, then there are 2 non-trivial orbitals. If their sizes are different then they are both necessarily symmetric and so the corresponding orbits are self-paired. Let their orbit lengths be $d_1,d_2$. Since $d_1+d_2+1=n$ and $d_1\neq d_2$, one of them satisfies $d>\frac{n-1}{2}$ and we may apply Corollary \ref{c. weak Dense Orbital Criterion}.

		Otherwise the two non-trivial orbitals are $O_1,O_2$ and their associated orbits have the same size. We show that these orbitals are symmetric.
		
		Suppose not, then $O_1^T=O_2$ and so $G$ is 2-homogeneous (transitive on the unordered 2-sets). Since $G$ is nonabelian simple, it must be even order by the Feit-Thompson Theorem \cite{feit1962solvability}. By Cauchy's Theorem it contains an involution $t$. By faithfulness of the action this involution is a non-trivial permutation and so interchanges some pair of points. But then by transitivity, conjugates of $t$ interchange every pair of points. Hence the action is in fact 2-transitive since we can swap any pair for another by 2-homogeneity and then reorder the pair with a conjugate of $t$ if needed. Consequently the action has rank 2 \contra.
		
		Therefore these orbitals are symmetric. Choosing either one gives an orbit graph of degree $|O_i|=\frac{n-1}{2}$ and so we are done by Theorem \ref{t. dense orbital}.
	\end{proof}
	
	As mentioned at the end of \S\ref{sec: method motivation}, the Dirac-type criteria (which are the 3 above) eliminate all but 7 groups. To our knowledge, the remaining groups do not have an action with an orbit of length $\ge\frac{n-1} 2$, and thus we look for another way to find a Hamilton path in an orbit graph. The way we do this is by using Jackson's Theorem \cite{jackson1980hamilton}, which makes the degree bound weaker by strengthening graph requirements. In our case this translates to working with stricter action requirements, in particular we require our action to be primitive. For completeness we define a primitive action:

	\begin{defi}[Group block]
		Let $G\curvearrowright X$ be a group action. We say that $B$ is a \emph{block} of $G$ if $\forall g\in G$ either $gB=B$ or $gB\cap B=\varnothing$. A partition of $X$ into blocks is called a \emph{block partition}.
	\end{defi}
	
	\begin{defi}[Primitive action]
		Let $G\curvearrowright X$ be a transitive group action. If the only block partitions of $X$ are the whole set $X$, or a partition into $|X|$ singletons, then the action is called \emph{primitive}.
	\end{defi}

	\begin{theorem}[Primitive Action Criterion]\label{t. Primitive Action Criterion}
		Let $G$ act primitively on $\Omega \coloneq G/H$ and let $n=|\Omega|$. Suppose one non-trivial symmetric orbital has an associated orbit graph with degree $k\ge \frac{n}{3}$, then $G/H$ admits a palindromic transversal.
	\end{theorem}
	\begin{proof}
		Let the orbit graph in question be $\Gamma$. $\Gamma$ is undirected since the orbital is symmetric. Suppose $\Gamma$ is not connected. Then its components form a non-trivial $G$-invariant partition of $\Omega$, contradicting primitivity; hence $\Gamma$ is connected. The graph is vertex-transitive since the action is transitive.
		
		Now we show it is 2-connected: if not then $\Gamma$ has a cut vertex. But then every vertex is a cut vertex by vertex-transitivity, contradicting the fact that every finite connected graph (on at least two vertices) has a non-cut vertex.
		
		We can now apply Jackson's Theorem \cite{jackson1980hamilton}: every 2-connected, $k$-regular graph on at most $3k$ vertices has
		a Hamilton cycle. All of these conditions have either been assumed or proven above. Similar to the Dense Orbital Criterion, this gives us a Hamilton path within one orbit graph and so we have a sequence of cosets with constant coset-pair colour sequence and thus a palindromic transversal by Proposition \ref{p. coset pair colour iff palindromic transversal}.
	\end{proof}

	\section{Proof of Theorem \ref{t. main theorem}}\label{sec: eliminations}

    In proving Theorem \ref{t. main theorem} we will, as promised, prove a stronger result:
    \begin{letteredthm}{A$'$}\label{t. superthm}
        A non-trivial finite group $G$ is not a cyclic group of prime order $\iff$ $G$ has a non-trivial subgroup $H<G$ such that $G/H$ admits a palindromic transversal.

        Moreover, every finite group admits a palindromic Hamiltonian Walk.
    \end{letteredthm}

    In the proof of this theorem we exclude each finite simple group as a counterexample. We provide a summary in Tables \ref{tab: summary not sporadic}, \ref{tab: summary sporadic} of how each finite simple group is excluded as a minimal counterexample for Theorem \ref{t. superthm}. A short application/proof of each chosen exclusion method is given in the appendices \S\ref{sec: lie} and \S\ref{sec: sporadic} and their locations are numbered in the table. We recall that these choices of exclusion are not unique (some other methods are shown in section \S\ref{sec. independent methods}), nor are the particular proofs given in the appendices for a method choice. Nonetheless, we now record the proof of Theorem \ref{t. superthm}.

    \begin{proof}[Proof of Theorem \ref{t. superthm}]
        We will prove both parts of the result simultaneously by the well-ordering principle. 
        
        $(\impliedby)$ If $G$ is a cyclic group of prime order then it has no non-trivial subgroups, and by Proposition \ref{p. C_n have palindromic Hamiltonian walk} it has a palindromic Hamiltonian walk.
        
        $(\implies)$ For the converse, suppose $G$ is not a cyclic group of prime order and that it does not admit a palindromic Hamiltonian walk. We may assume $|G|$ is minimal and thus by Corollary \ref{c. min c/e has no palindromic transversal} it has no proper subgroup $H$ admitting a palindromic transversal.
        
        Similar to the proof of Corollary \ref{c. min c/e is simple}, $G$ must be simple. Indeed, if $G$ is not simple then it has a non-trivial normal subgroup $N$ and by minimality, $G/N$ has a palindromic Hamiltonian walk (just as in the proof of Corollary \ref{c. min c/e is simple} --- and so $G$ also has a palindromic Hamiltonian walk). But a palindromic Hamiltonian walk on $G/N$ is also a palindromic transversal on $G/N$ \contra.
        
        Now we use CFSG. If $G$ is cyclic and not of prime order then it is not simple. If $G\cong\mathfrak A_n$ then the construction in Proposition \ref{p. A_n has palindromic Hamiltonian walk} gives a palindromic transversal of $\mathfrak A_n/\mathfrak A_{n-1}$ (and thus a palindromic Hamiltonian walk). Tables \ref{tab: summary not sporadic} and \ref{tab: summary sporadic} record the exclusion of the finite groups of Lie type and the sporadic groups as minimal counterexamples. Thus no such group $G$ exists.
    \end{proof}
	
	\begin{table}[h!]
		\centering
		\begin{tabular}{|c|c|c|}
			\hline
			\textbf{\underline{Group}}& \textbf{\underline{Exclusion Method}}& \textbf{\underline{Result Location}} \\
			\hline
			\multicolumn{3}{|c|}{\textbf{Cyclic Groups}}\\
			\hline
			$C_p, p$ prime& Explicit Construction & Proposition \ref{p. C_n have palindromic Hamiltonian walk}\\
			\hline
			\multicolumn{3}{|c|}{\textbf{Alternating Groups}}\\
			\hline
			$\mathfrak{A}_n,n\ge 5$& Explicit Construction &Proposition \ref{p. A_n has palindromic Hamiltonian walk}\\
			\hline
			\multicolumn{3}{|c|}{\textbf{Finite Groups of Lie Type}}\\
			\hline
			\multicolumn{3}{|c|}{Classical Types}\\
			\hline
			$A_n(q),n\ge 1$& Rank 2 Criterion&\S\ref{group: classical}\\
			$\phantom{}^2A_n(2)$& Rank 2 Criterion&\S\ref{group: classical}\\
			$\phantom{}^2A_n(q),n\ge 3$& Rank 3 Criterion&\S\ref{group: classical}\\
			$B_n(q),n\ge 2$& Rank 3 Criterion&\S\ref{group: classical}\\
			$C_n(q),n\ge 2$& Rank 3 Criterion&\S\ref{group: classical}\\
			$D_n(q),n\ge 4$& Rank 3 Criterion&\S\ref{group: classical}\\
			$^2D_n(q), n\ge 4$& Rank 3 Criterion&\S\ref{group: classical}\\
			\hline
			\multicolumn{3}{|c|}{Exceptional Untwisted Types}\\
			\hline
			$G_2(q)$& Dense Orbital Criterion&\S\ref{group: G2}\\
			$F_4(q),q>2$& Dense Orbital Criterion&\S\ref{group: F4}\\
			$F_4(2)$& Primitive Action Criterion&\S\ref{group: F4}\\
			$E_6(q)$& Rank 3 Criterion&\S\ref{group: E6}\\
			$E_7(q)$& Dense Orbital Criterion&\S\ref{group: E7}\\
			$E_8(q)$& Dense Orbital Criterion&\S\ref{group: E8}\\
			\hline
			\multicolumn{3}{|c|}{Exceptional Twisted Types}\\
			\hline
			$^2E_6(q)$& Dense Orbital Criterion&\S\ref{group: 2E6}\\
			$^3D_4(q)$& Dense Orbital Criterion&\S\ref{group: 3D4}\\
			\hline
			\multicolumn{3}{|c|}{Suzuki and Ree Types}\\
			\hline
			$^2B_2(2^{2m+1}), m\ge 1$& Rank 2 Criterion&\S\ref{group: 2B2}\\
			$^2G_2(3^{2m+1}), m\ge 1$& Rank 2 Criterion&\S\ref{group: 2G2}\\
			$^2F_4(2^{2m+1}), m\ge 1$& Dense Orbital Criterion&\S\ref{group: 2F4}\\
			\hline
			\multicolumn{3}{|c|}{Tits Group}\\
			\hline
			$^2F_4(2)'$& Dense Orbital Criterion&\S\ref{group: Tits}\\
			\hline
		\end{tabular}
		\caption{Summary of simple non-sporadic group exclusions}
		\label{tab: summary not sporadic}
	\end{table}
	
	\begin{table}[h!]
		\centering
		\begin{tabular}{|c|c|c|}
			\hline
			\textbf{\underline{Sporadic Group}}& \textbf{\underline{Exclusion Method}} &\textbf{\underline{Result Location}}\\
			\hline
			\multicolumn{3}{|c|}{Mathieu Groups}\\
			\hline
			$M_{11},M_{12},M_{22},M_{23},M_{24}$& Rank 2 Criterion&\S\ref{group: Mathieu}\\
			\hline
			\multicolumn{3}{|c|}{Leech Lattice Groups}\\
			\hline
			$HS,Co_3$& Rank 2 Criterion&\S\ref{group: HS,Co3}\\
			$J_2,McL,Suz, Co_2$& Rank 3 Criterion&\S\ref{group: J2 McL Suz Co2}\\
			$Co_1$& Primitive Action Criterion&\S\ref{group: Co1}\\
			\hline
			\multicolumn{3}{|c|}{Monster Sections}\\
			\hline
			$He$& Dense Orbital Criterion&\S\ref{group: He}\\
			$HN$& Primitive Action Criterion&\S\ref{group: HN}\\
			$Th$& Dense Orbital Criterion&\S\ref{group: Th}\\
			$Fi_{22},Fi_{23},Fi_{24}'$& Rank 3 Criterion&\S\ref{group: Fischer}\\
			$B$& Dense Orbital Criterion&\S\ref{group: Baby Monster}\\
			$M$& Dense Orbital Criterion&\S\ref{group: Monster}\\
			\hline
			\multicolumn{3}{|c|}{Pariahs}\\
			\hline
			$J_1$& Primitive Action Criterion&\S\ref{group: J1}\\
			$O'N$& Primitive Action Criterion&\S\ref{group: O'N}\\ 
			$Ru$& Rank 3 Criterion&\S\ref{group: Ru}\\
			$J_4$& Primitive Action Criterion&\S\ref{group: J4}\\
			$Ly$& Dense Orbital Criterion&\S\ref{group: Ly}\\
			$J_3$& Explicit computation&\S\ref{group: J3}\\
			\hline
		\end{tabular}
		\caption{Summary of sporadic group exclusions}
		\label{tab: summary sporadic}
	\end{table}
	
	\subsection{The Janko group $J_3$}\label{group: J3}
	To our knowledge, the Janko group $J_3$ does not meet any of the criteria above for any known actions, nor can be excluded with any of the results in section \S\ref{sec. independent methods}. However, its primitive action on $J_3/L_2(16).2$ (degree 6156, maximum suborbit length 2040) misses the boundary for the Primitive Action Criterion by only a small margin:
	$$ 6156-3\times 2040=36$$
	The condition to use Jackson's Theorem in Theorem \ref{t. Primitive Action Criterion} is only sufficient, not necessary. Thus being this close to the boundary indicates that a Hamilton path may exist on the orbit graph of maximal degree. Indeed, we have run an explicit computation using a GAP protocol and have found such a path to exist, thus demonstrating that $J_3/L_2(16).2$ admits a palindromic transversal using identical reasoning to Theorems \ref{t. dense orbital} and \ref{t. Primitive Action Criterion}. The code is provided in the GitHub repository found at \url{https://github.com/JBirns/PHW_Janko_3}.
	
	\section{Independent Methods}\label{sec. independent methods}
	As noted above, the methods we used in the previous sections are by no means unique. The choice of the above methods was made for the sole aesthetic reason that it allowed for almost all groups to be dealt with using a single motivating framework. We document here some alternate methods that can be used.
	
	\subsection{Use of Previously Shown Methods}
	For completeness, we first note that the alternating groups have a natural 2-transitive action on $[n]$ and so the Rank 2 Criterion could exclude them, but when easy to construct, an explicit construction is preferable and so we provided one.
	
	In addition, the majority of the actions that were used to apply the Dense Orbital Criterion were in fact primitive, and so the Primitive Action Criterion could be used instead. However, given that a weaker condition sufficed, we chose to use it.
	
	Now we provide new solution methods.
	
	\subsection{Soluble Factorisation}
	We discuss an extension of Corollary \ref{c. soluble} which provides the existence of palindromic transversals on groups admitting a soluble factorisation, and thus can be used to exclude such groups as minimal counterexamples via Corollary \ref{c. min c/e has no palindromic transversal}.
	
	\begin{theorem}[Soluble factorisation]\label{t. soluble factorisation}
		Let $G$ admit a factorisation $G=SH$ where $S$ is a soluble group. Then $G/H$ admits a palindromic transversal. 
	\end{theorem}
	
	In order to prove this theorem we will need the following lemma.
	\begin{lemma}[Transitivity of transversals]\label{l. trasitivity of palindromic transversals}
		Suppose $M\le H\le G$. If $M$ has a palindromic transversal in $H$ and $H$ has a palindromic transversal in $G$, then $M$ has a palindromic transversal in $G$. 
	\end{lemma}
	\begin{proof}
		We apply an analogue of the argument in Lemma \ref{l. reduction Lemma}. Let $(a_i)_{i=1}^s$ be the palindromic transversal of $H/M$ and $(b_i)_{i=1}^t$ be the palindromic transversal of $G/H$. Set $W=a_1a_2\dots a_s$ and $\gamma_i=W^{-1}b_i$. Then, writing $S\sqcdot T$ to represent the concatenation of sequences $S$ and $T$,
		$$(a_i)_{i=1}^s\sqcdot(\gamma_1)\sqcdot(a_i)_{i=1}^s\sqcdot(\gamma_2)\sqcdot(a_i)_{i=1}^s\sqcdot\dots \sqcdot(a_i)_{i=1}^s\sqcdot(\gamma_t)\sqcdot(a_i)_{i=1}^s$$
		is a palindromic transversal for $G/M$.
	\end{proof}
	
	\begin{proof}[Proof of Theorem \ref{t. soluble factorisation}] The bulk of this proof is to prove the following claim:
		\begin{claim}
			All subgroups $L$ of soluble groups $S$ admit a palindromic transversal in $S$.
		\end{claim}
		\begin{claim_proof}
			By induction on $[S:L]$. The base case $L=S$ is trivial. Now consider a maximal subgroup $M$ (note that this group must also be soluble) with $L\le M<S$. By the induction hypothesis, $M/L$ and $S/M$ admit palindromic transversals and thus so too does $S/L$ by Lemma \ref{l. trasitivity of palindromic transversals}. Hence it suffices to show the existence of a palindromic transversal for $L<S$ with $L$ maximal.

			Let $C=\text{core}_S(L)=\cap_{s\in S}s^{-1}Ls$. Define $S'=S/C, L'=L/C$. We note the following properties:
			
			\begin{enumerate}
				\item Since $S$ is soluble then so is $S'$\label{SF property: soluble}
				\item $L'<S'$ is maximal since $L<S$ is maximal\label{SF property: maximal}
				\item The action of $S'$ on $S'/L'$ is primitive since $L'$ maximal\label{SF property: primitive}
				\item The action of $S'$ on $S'/L'$ is faithful since $C=\text{core}_S(L)$\label{SF property: faithful}
			\end{enumerate}
			
			Now, let $V$ be a non-trivial minimal normal subgroup of $S'$. Since $S'$ is soluble, $V$ must be an elementary abelian $p$-group by \cite[Lemma 3.11]{Isaacs2008}. We now wish to show that the induced action $V \curvearrowright S'/L'$ is regular.
			
			Since $V\triangleleft S'$, its orbits on $S'/L'$ form a system of blocks for $S'$. Furthermore, the action must be transitive because $V$ is non-trivial and the action is faithful (by property \ref{SF property: faithful}). Let $x,y\in S'/L'$, then by transitivity, $V_x=vV_yv^{-1}$ for some $v\in V$. But $vV_yv^{-1}=V_y$ since $V$ abelian, hence all point stabilisers are equal. By faithfulness, (property \ref{SF property: faithful}) we have all point stabilisers are trivial. Consequently, the action is regular.
			
			By regularity we have $V\cap L'=1$ and $S'=VL'$. Hence $|S'|=|V|\cdot |L'|$ and so every coset of $L'$ contains exactly one element of $V$, or simply, that $V$ acts as a set of distinct representatives for the cosets of $L'$. Hence a palindromic Hamiltonian walk on $V$ gives a transversal on $S'/L'$.
			
			Since $V$ is abelian, it is also soluble and so has a palindromic Hamiltonian walk by Corollary \ref{c. soluble}. Lift its elements (preserving choice, if an element is repeated) to $S$. The lifted sequence is palindromic since it came from a palindromic Hamiltonian walk and is a transversal by the above. Thus $S/L$ admits a palindromic transversal and the claim is proved.
		\end{claim_proof}
		
		Finally, let $G=SH$ with $S$ soluble and set $I=S\cap H$. Then we have a bijection
		\begin{align*}
			\phi:S/I&\rightarrow G/H\\
			sI&\mapsto sH
		\end{align*}
		via the analogue of the Second Isomorphism Theorem for groups.
		
		By the claim, $S/I$ admits a palindromic transversal and thus so does $G/H$ using $\phi$.
	\end{proof}

	In Burness--Li \cite{burness2021solvable} and Li--Xia \cite{li2022factorizations}, exactly such factorisations are studied. In \cite[table 4.3]{li2022factorizations} we are provided with soluble factorisations of sporadic groups $M_{11},M_{12},M_{23},HS$. Using \cite[proposition 4.3 (a)]{li2022factorizations} we obtain that $\mathfrak{A}_n, n\ge 6$ has such a factorisation (e.g. consider the pair $(S,H)$ to be $(C_n,\mathfrak A_{n-1})$ for $n$ odd). Numerous groups of Lie type are addressed in both \cite{burness2021solvable} and \cite{li2022factorizations}. In all of these cases the Soluble Factorisation Theorem immediately applies.
	
	\subsection{Involutory Near-Derangement Criterion}
	
	The motivation for the dense orbital criteria was to find a Hamilton path in an orbit graph. Essentially, this was a way to construct a monochromatic colour sequence, but this is a much stronger requirement than a palindromic colour sequence. We find a way to construct non-constant palindromic colour sequence (and hence a palindromic transversal).
	\begin{theorem}[Involutory Near-Derangement Criterion]
		Let $G$ be a group of even order acting on $\Omega=G/H$ faithfully and transitively. Let every orbital be symmetric. Furthermore let there be some involution $\tau\in G$ which has at most one fixed point. Then $G/H$ admits a palindromic transversal.
	\end{theorem}
	\begin{proof}
		Write $n=|\Omega|, r=\lfloor \frac{n}{2}\rfloor$. Under the action, the involution $\tau$ partitions $\Omega$ into pairs and at most one fixed point. If $n$ is odd then there will be a fixed point $F$ and if even then there will be no fixed point. From each pair choose one coset $C_i$ so the pairs become $\{C_i,\tau C_i\}_{i=1}^{r}$.
		
		Now order the cosets as
		$$\begin{cases}
			C_1,C_2,\dots,C_r,\tau C_r,\dots, \tau C_1 & ;\hspace{5pt}n \text{ even}\\
			C_1,C_2,\dots,C_r,F,\tau C_r,\dots, \tau C_1 &;\hspace{5pt} n \text{ odd}
		\end{cases}$$
		
		We claim this sequence has palindromic colour sequence. Indeed, suppose two consecutive cosets in the first half are $uH,vH$
		\begin{align*}
			\kappa(\tau vH,\tau uH)&=Hv^{-1}\tau^{-1}\tau uH\\
			&=Hv^{-1}uH\\
			&=(Hu^{-1}vH)^{-1}\\
			&=\kappa(uH,vH)^{-1}\\
			&=\kappa(uH,vH)\text{ since all orbitals are symmetric}
		\end{align*}
		Therefore the colour sequence is palindromic and we have a palindromic transversal by Proposition \ref{p. coset pair colour iff palindromic transversal}.
	\end{proof}
	$F_4(q)$ satisfies the Dense Orbital Criterion for all $q\ge 3$, but for $q=2$ we needed the extra strength of the Primitive Action Criterion. However, the Involutory Near-Derangement Criterion would also suffice. Indeed, we find in Lawther \cite[proposition 5.2]{lawther2025d4} that the action of $F_4(2)$ on $F_4(2)/\phantom{}^3D_4(2).3$ has all orbits self-paired. Furthermore, in Burness-Korhonen \cite[proposition 6.2]{burness2025fixed} it is proved that $F_4(2)/\phantom{}^3D_4(2).3$ is not a 2-elusive action, i.e. it contains a derangement of order 2. Thus the Involutory Near-Derangement Criterion suffices.
	
	With minimal work (since the socle of a simple group is itself), several other exceptional groups of Lie type can be found to have involutory derangements using the results found in Burness-Korhonen \cite{burness2025fixed} and checking orbit lengths in the permitted actions for distinctness (as a sufficient condition for all orbits being self-paired).
	
	The same can be said for some sporadic groups. For example, we needed the Primitive Action Criterion to show the existence of a palindromic transversal in $Co_1$, but we could also use the Involutory Near-Derangement Criterion here. Consider the data in the ATLAS \cite{AtlasV3} concerning the action on $Co_1/Co_2$; it shows that an action by an element in the conjugacy class $2B$ is an involutory derangement. In addition it has 4 distinct suborbit lengths and so all orbits are self-paired. Hence the Involutory Near-Derangement Criterion applies.
	
	Exactly the same argument (and data source) can apply to other sporadic groups such as $M_{12},M_{24},HS,J_2$, and $Ru$.
	
	\section{Avenues for Further Research}
	
	Given that Theorem \ref{t. main theorem} is both universal for groups and its proof uses CFSG, a natural question to follow is whether there is a CFSG-free proof of the result. This approach to problems was previously of greater import due to a mild degree of scepticism about the reliability of CFSG within the mathematical community prior to the recent Lean verification \cite{axiom-cfsg}. However, CFSG-free proofs remain desirable, not least because use of CFSG restrains generalisation of constructions to finite groups, and is often seen as having an aesthetic drawback of relying on casework. Notable examples of work in this direction are \cite{pyber2016cfsg} and \cite{larsen2011finite}. Conversely, many important results, such as the Schreier Conjecture, are not known to have CFSG-free proofs.
	
	\bibliographystyle{plain}
	\bibliography{bibliography}

	\section{Appendix: Example Proofs for Finite Groups of Lie Type}\label{sec: lie}
	\subsection{Classical Types}\label{group: classical}
	$A_n(q)$ are listed (with the notation $PSL(n+1,q)$) in the table of 2-transitive (equivalently permutation rank 2) groups in Cameron \cite{cameron1981finite}. Hence they are excluded by the Rank 2 Criterion.

    For the remaining classical groups we have that the full isometry groups $GU_{n+1}(q)$, $GO_{2n+1}(q)$, $ Sp_{2n}(q)$, $GO_{2n}^+(q)$, and $GO_{2n}^-(q)$ have rank 3 actions on the singular 1-spaces of the natural module as studied by Sin--Tiep \cite{sin2005rank} and listed in \S2.1 there. In \cite[\S\S2.5.3, 2.6.5, 2.7.6]{brouwer2022strongly} their associated simple groups $\phantom{}^2A_n(q)$, $B_n(q)$, $C_n(q)$, $D_n(q)$, and $\phantom{}^2D_n(q)$ are shown to have rank 3 actions as well, with two exceptions which are not simple\footnote{They flag that $B_2(2)\cong C_2(2)\cong S_6$ which is not simple. The derived subgroup however is $A_6$ and so is dealt with by Proposition \ref{p. A_n has palindromic Hamiltonian walk}.}.
	
	\begin{table}[!h]
		\centering
		\begin{tabular}{|c|c|}
			\hline
			Group in Sin--Tiep & Rank 3 action exists from\\
			\hline
            $GU_{n+1}(q)$&$n\ge 3$\\
			$GO_{2n+1}(q)$&$n\ge 2$\\
			$Sp_{2n}(q)$&$n\ge 2$\\
			$GO_{2n}^+(q)$&$n\ge 4$\\
			$GO_{2n}^-(q)$&$n\ge 4$\\
			\hline
		\end{tabular}
		\caption{Rank 3 cutoff table for classical Lie type groups}
		\label{tab: classical lie type}
	\end{table}

	We note that these actions are documented for sufficiently large $n$ as shown in the right column of Table \ref{tab: classical lie type}. We resolve the other low-dimensional cases now.

    The group $\phantom{}^2A_2(q)$ is listed (with the notation $PSU(3,q)$) in the table of 2-transitive (equivalently permutation rank 2) groups in Cameron \cite{cameron1981finite}. Hence it is excluded by the Rank 2 Criterion.
    
    The remaining low-dimensional cases can be resolved using standard isomorphisms to families already covered:
	\begin{align*}
		B_1(q)&\cong A_1(q)\\
		C_1(q)&\cong A_1(q)\\
		D_2(q)&\cong A_1(q)\times A_1(q)\text{, not simple}\\
		D_3(q)&\cong A_3(q)\\
		^2D_3(q)&\cong \phantom{}^2A_3(q)
	\end{align*}

	\subsection{Exceptional Untwisted Types}
	\subsubsection{$G_2(q)$}\label{group: G2}
	For $q=2, G_2(2)$ is not simple and $G_2(2)'\cong U_3(3)=\phantom{}^2A_2(3)$ so is covered above.
	
	Otherwise consider the values provided by Vasilyev \cite[Theorem 1]{vasilyev1996minimal_GF}.
	
	For $q=3$, we have an action with $n=351$ with maximal suborbit length $224>\frac{351-1}{2}$ so we can apply the Dense Orbital Criterion.
	
	For $q=4$, we have an action with $n=416$ with maximal suborbit length $315>\frac{416-1}{2}$ so we can apply the Dense Orbital Criterion.
	
	For $q>4$, we have an action with $n=\frac{q^6-1}{q-1}=q^5+q^4+q^3+q^2+q+1$ and contains $q^5$ as a non-trivial suborbit length. For all $q\ge 2$ it holds that $q^5>q^4+q^3+q^2+q+1$ and so we can apply the Dense Orbital Criterion.
	
	\subsubsection{$F_4(q)$}\label{group: F4}
	In this case we will be using the action provided by Vasilyev \cite[Theorem 2]{vasilyev1996minimal_GF}.
	
	For $q>2$ we have an action with $n=\frac{(q^{12}-1)(q^4+1)}{q-1}$ with one of the listed suborbit lengths $q^{15}$. Solving the polynomial inequality
	$$\frac{(q^{12}-1)(q^4+1)}{q-1}-1<2q^{15}$$
	gives integer solution $q\ge 3$ and so for $q\ge 3$ we may apply the Dense Orbital Criterion.
	
	For $q=2$ the same action falls short for the Dense Orbital Criterion, but is in fact primitive, and when evaluated at $q=2$, gives $q^{15}$ a unique suborbit length and thus its corresponding orbital is symmetric. Observing that 
	$$\frac{(q^{12}-1)(q^4+1)}{q-1}=69615<98304=3q^{15}$$
	we may apply the Primitive Action Criterion.
	\subsubsection{$E_6(q)$}\label{group: E6}
	These groups have a rank 3 action on the cosets of a $D_5(q)$-parabolic as stated in Liebeck--Saxl \cite[Table 1]{liebeck1986finite}, and so we may apply the Rank 3 Criterion.
	
	\subsubsection{$E_7(q)$}\label{group: E7}
	In this case we will be using the action provided by Vasilyev \cite[Theorem 2]{vasilyev1997minimal_E}. The action provided has degree $\frac{(q^{14}-1)(q^9+1)(q^5+1)}{q-1}$. One of the listed suborbit lengths is $q^{27}$ and the integer solution of
	$$\frac{(q^{14}-1)(q^9+1)(q^5+1)}{q-1}-1<2q^{27}$$
	is $q\ge 3$ so we may apply the Dense Orbital Criterion for $q\ge 3$. However for $q=2$ we may use a different listed suborbit length of $q^{10}\frac{(q^9-1)(q^8+q^4+1)}{q-1}$, which satisfies the Dense Orbital Criterion inequality in this case.
	
	\subsubsection{$E_8(q)$}\label{group: E8}
	In this case we will be using the action provided by Vasilyev \cite[Theorem 3]{vasilyev1997minimal_E}. The action provided has degree $\frac{(q^{30}-1)(q^{12}+1)(q^{10}+1)(q^6+1)}{q-1}$. One of the listed suborbit lengths is $q^{57}$ and the integer solution of
	$$\frac{(q^{30}-1)(q^{12}+1)(q^{10}+1)(q^6+1)}{q-1}-1<2q^{57}$$
	is $q\ge 3$ so we may apply the Dense Orbital Criterion for $q\ge 3$. However for $q=2$ we may use a different listed suborbit length of $q^{29}\cdot\frac{(q^{14}-1)(q^9+1)(q^5+1)}{q-1}$, which satisfies the Dense Orbital Criterion inequality in this case.
	
	\subsection{Exceptional Twisted Types}
	\subsubsection{$^2E_6(q)$}\label{group: 2E6}
	In this case we will be using the action provided by Vasilyev \cite[Theorem 4]{vasilyev1998minimal_twist}. He gives an action with degree
	$\frac{(q^{12}-1)(q^6-q^3+1)(q^4+1)}{q-1}$ with a listed suborbit length $q^{21}$. The inequality
	$$\frac{(q^{12}-1)(q^6-q^3+1)(q^4+1)}{q-1}-1<2q^{21}$$
	has integer solution $q\ge 2$, so we may apply the Dense Orbital Criterion.
	
	\subsubsection{$^3D_4(q)$}\label{group: 3D4}
	In this case we will be using the action provided by Vasilyev \cite[Theorem 3]{vasilyev1998minimal_twist}. He  gives an action with degree
	$(q^8+q^4+1)(q+1)$ with a listed suborbit length $q^{9}$. The inequality
	$$(q^8+q^4+1)(q+1)-1<2q^{9}$$
	has integer solution $q\ge 2$, so we may apply the Dense Orbital Criterion.
	
	\subsection{Suzuki and Ree Types}
	\subsubsection{$^2B_2(2^{2m+1})$}\label{group: 2B2}
	This is listed as having a 2-transitive action in Cameron \cite{cameron1981finite} and so we may apply the Rank 2 Criterion.
	\subsubsection{$^2G_2(3^{2m+1})$}\label{group: 2G2}
	This is listed as having a 2-transitive action in Cameron \cite{cameron1981finite} and so we may apply the Rank 2 Criterion.
	\subsubsection{$^2F_4(2^{2m+1})$}\label{group: 2F4}
	In this case we will be using the action provided by Vasilyev \cite[Theorem 5]{vasilyev1998minimal_twist}. The provided action has degree $(q^6+1)(q^3+1)(q+1)$ and a listed suborbit length of $q^{10}$. The integer solution to 
	$$(q^6+1)(q^3+1)(q+1)-1<2q^{10}$$
	is  $q\neq 0,1$ so we may apply the Dense Orbital Criterion.
	
	\subsection{The Tits Group}\label{group: Tits}
    $\phantom{}^2F_4(2)'$ has an action of rank 5 on $\phantom{}^2F_4(2)'/2.[2^8]:5:4$ (1755 points) and one of the listed suborbit lengths in the MFER data \cite{MFERdata} is 1024.
	$$1755-1<2\times 1024$$
	and so we may apply the Dense Orbital Criterion.

	\section{Appendix: Example Proofs for Sporadic Groups}\label{sec: sporadic}
	\subsection{Mathieu Groups}\label{group: Mathieu}
	The simple sporadic Mathieu groups, $M_{11},M_{12},M_{22},M_{23},M_{24}$ all have 2-transitive actions as listed in Cameron \cite{cameron1981finite}, and so we are done by the Rank 2 Criterion.
	
	\subsection{Leech Lattice Groups}\label{group: HS,Co3}
	\subsubsection{The Higman-Sims group $HS$, and the Conway group $Co_3$}
	These groups are listed as having a 2-transitive action in Cameron \cite{cameron1981finite} and so we may apply the Rank 2 Criterion.
	\subsubsection{The Janko group $J_2$, the McLaughlin group $McL$, The Suzuki group $Suz$, and the Conway group $Co_2$}\label{group: J2 McL Suz Co2}
	These groups are listed as having a rank 3 action in Liebeck--Saxl \cite[Table 2]{liebeck1986finite}, and so we may apply the Rank 3 Criterion.
	\subsubsection{The Conway group $Co_1$}\label{group: Co1}
	For $Co_1$, consider the primitive action on $Co_1/Co_2$ (98280 points) as documented in the ATLAS \cite{AtlasV3}. It has 4 distinct suborbit lengths and so all orbits are self-paired. One of the listed suborbit lengths is 47104 and $98280<141312=3\times 47104$, so we may apply the Primitive Action Criterion.
	
	\subsection{Monster Sections}
	\subsubsection{The Held group $He$}\label{group: He}
	For $He$, consider the primitive action on 2058 points as documented in the ATLAS \cite{AtlasV3}. This has a suborbit of length 1360. $2058-1<2720=2\times 1360$, so we may apply the Dense Orbital Criterion.
	\subsubsection{The Harada–Norton group $HN$}\label{group: HN}
	$HN$ has an action of rank 9 on $HN/2.HS.2$ (1539000 points) and one of the listed suborbit lengths in the MFER data \cite{MFERdata} is 739200. All suborbit lengths are distinct and so all orbits are self-paired. The action is primitive since $2.HS.2$ is a maximal subgroup of $HN$. Furthermore
	$$1539000<3\times 739200$$
	and so we may apply the Primitive Action Criterion.
	\subsubsection{The Thompson group $Th$}\label{group: Th}
	$Th$ has an action of rank 11 on $Th/\phantom{}^3D_4(2).3$ (143127000 points) and one of the listed suborbit lengths in the MFER data \cite{MFERdata} is 105670656.
	$$143127000-1<2\times 105670656$$
	and so we may apply the Dense Orbital Criterion.
	
	\subsubsection{The Fischer groups $Fi_{22},Fi_{23},Fi_{24}'$}\label{group: Fischer}
	These groups have rank 3 actions as listed in Liebeck--Saxl \cite[Table 2]{liebeck1986finite}, and so we may apply the Rank 3 Criterion.
	\subsubsection{The Baby Monster group $B$}\label{group: Baby Monster}
	For $B$, consider the primitive action on $B/2\cdot \phantom{}^2E_6(2):2$ (13571955000 points) as discussed in Praeger--Soicher \cite{praeger1996low}. This has a suborbit of length 11174042880. $$13571955000-1<22348085760=2\times 11174042880$$ so we may apply the Dense Orbital Criterion.
	\subsubsection{The Monster group $M$}\label{group: Monster}
	$M$ has an action of rank 9 on $M/2.B$ (97239461142009186000 points) and one of the listed suborbit lengths in the MFER data \cite{MFERdata} is 64353605265653760000.
	$$97239461142009186000-1<2\times 64353605265653760000$$
	and so we may apply the Dense Orbital Criterion.
	
	\subsection{Pariahs}
	\subsubsection{The Janko group $J_1$}\label{group: J1}
	For $J_1$, consider the primitive action on $J_1/L_2(11)$ (266 points) as documented in the ATLAS \cite{AtlasV3}. This has 5 distinct suborbit lengths and so all orbits are self-paired. One of the listed suborbit lengths is 132 and $266<396=3\times 132$, so we may apply the Primitive Action Criterion.
	\subsubsection{The O'Nan group $O'N$}\label{group: O'N}
	For $O'N$, consider the primitive action on 122760 points as documented in the ATLAS \cite{AtlasV3}. It has 5 distinct suborbit lengths and so all orbits are self-paired. One of the listed suborbit lengths is 58653 and $122760<175959=3\times 58653$, so we may apply the Primitive Action Criterion.
	\subsubsection{The Rudvalis group $Ru$}\label{group: Ru}
	$Ru$ has a rank 3 action as listed in Liebeck--Saxl \cite[Table 2]{liebeck1986finite}, and so we may apply the Rank 3 Criterion.
	\subsubsection{The Janko group $J_4$}\label{group: J4}
	$J_4$ has an action of rank 7 on $J_4/2^{11}{:} M_{24}$ (173067389 points) and one of the listed suborbit lengths in the MFER data \cite{MFERdata} is 82575360. All suborbit lengths are distinct and so all orbits are self-paired. The action is primitive since $2^{11}{:}M_{24}$ is a maximal subgroup of $J_4$. Furthermore
	$$173067389 <3\times 82575360$$
	and so we may apply the Primitive Action Criterion.
	\subsubsection{The Lyons group $Ly$}\label{group: Ly}
	For $Ly$, consider the action on $Ly/G_2(5)$ (8835156 points) as discussed in Praeger--Soicher \cite{praeger1996low}. This has a suborbit of length 5812500. $$8835156-1< 2\times 5812500$$ so we may apply the Dense Orbital Criterion.
	
	This concludes our investigation of the finite simple groups.
	
\end{document}